\documentclass[12pt, twoside, leqno]{article}
\usepackage{amsmath,amsthm,amssymb}
\usepackage{tikz}
\usepackage{placeins}
\usepackage{booktabs}
\usepackage[colorlinks=true,allcolors=blue]{hyperref}
\numberwithin{equation}{section}

\DeclareMathOperator{\Con}{Con}
\DeclareMathOperator{\cd}{cd}
\DeclareMathOperator{\con}{con}
\DeclareMathOperator{\Ji}{J}
\DeclareMathOperator{\Id}{Id}
\DeclareMathOperator{\Max}{Max}
\newcommand{\difj}{\mathtt{dif}_{j}}
\newcommand{\difm}{\mathtt{dif}_{m}}
\newcommand{\balpha}{\boldsymbol{\alpha}}
\newcommand{\bbeta}{\boldsymbol{\beta}}
\newcommand{\btheta}{\boldsymbol{\theta}}
\newcommand{\blambda}{\boldsymbol{\lambda}}
\newcommand{\bgamma}{\boldsymbol{\gamma}}
\newcommand{\bdelta}{\boldsymbol{\delta}}
\newtheorem{lemma}{Lemma}[section]
\newcommand{\MainTheorem}{\hyperlink{main-theorem}{\textbf{Main Theorem}}}
\newtheorem{corollary}[lemma]{Corollary}

\tikzset{
  latold/.style={circle,fill=black,inner sep=1.9pt,outer sep=0pt},
  latnew/.style={circle,draw=black,fill=white,line width=.7pt,
                 inner sep=2.25pt,outer sep=0pt},
  latedge/.style={line width=.65pt}
}
\begin{document}
\title{A sharp bound on congruence density\\ in finite lattice extensions}
\author{G. Gr\"atzer}
\date{}

\frenchspacing

\textwidth=13.5cm
\textheight=23cm
\parindent=16pt
\oddsidemargin=-0.5cm
\evensidemargin=-0.5cm
\topmargin=-0.5cm
\linespread{1.2}

\maketitle
\begin{abstract}
The \emph{congruence density} of a finite lattice of order $n$ is its number
of congruences divided by $2^{n-1}$. Let $S$ be a sublattice of a
finite lattice $L$. Let $d$ be the larger of the increases from $S$
to $L$ in the numbers of join-reducible and meet-reducible elements.
We prove that the congruence density of $L$ is at most $2^{-d}$
times that of $S$, answering a question of G\'abor~Cz\'edli. For every
positive integer $k$, we construct an inclusion in which both
increases are $k$ and this bound is attained.
\end{abstract}

\section{Introduction}\label{sec:intro}

A chain with $r$ more elements than another has $2^r$ times as
many congruences. Can the factor be larger for an inclusion of
finite lattices? Let $S$ be a sublattice of a finite lattice $L$,
write $\Con L$ for the congruence lattice of $L$, and put $r=|L|-|S|$.
G.~Cz\'edli \cite[p.~32]{GC25a} asked whether $|\Con L|\leq 2^r|\Con S|$ always
holds.

A chain is an ordered set in which any two elements are comparable.
In a chain of order $n$, choose any subset of the $n-1$ edges
(consecutive pairs) to collapse. Cutting at the remaining edges gives
the blocks of a congruence. Every congruence arises from just one
such choice. Thus the chain has $2^{n-1}$ congruences. Every other
lattice of order $n$ has fewer \cite{Freese1997}. Following
G.~Cz\'edli \cite{GC25,GC25a}, we call the ratio
\begin{equation}\label{eq:density}
   \cd(A)=\frac{|\Con A|}{2^{|A|-1}}
\end{equation}
the \emph{congruence density} of $A$.

G.~Cz\'edli's question is therefore whether $\cd(L)\leq\cd(S)$.
Write $j(A)$ for the number of \emph{join-reducible} elements of $A$,
those that are joins of two strictly smaller elements. Define $m(A)$
dually for meets. Put
\begin{align*}
 \difj&=j(L)-j(S),\\
 \difm&=m(L)-m(S).
\end{align*}
\begin{MainTheorem}\hypertarget{main-theorem}{}\textbf{.}
For every sublattice $S$ of a finite lattice $L$,
\begin{equation}\label{eq:main-bound}
   \cd(L)\leq 2^{-\max(\difj,\difm)}\cd(S).
\end{equation}
\end{MainTheorem}

Joins and meets in $S$ are preserved in $L$, so both differences
are nonnegative. Thus $\cd(L)\leq\cd(S)$, answering Cz\'edli's
question.
If either difference is positive, the density drops by a factor of
at least two.

The three-element chain $C_3=\{0<a<1\}$ illustrates the factor
$1/2$. Adjoin a second element $c$ between $0$ and $1$, incomparable
with $a$. The resulting lattice is the four-element square $B_2$.
The two lattices have four congruences each. Their densities are
$\cd(C_3)=1$ and $\cd(B_2)=4/8=1/2$. The top is now the join of $a$ and $c$, and the bottom
is their meet. Thus $\difj=\difm=1$, and the bound is attained. Both
elements that have become reducible already belonged to $C_3$.
Gluing together $k$ squares gives equality in \eqref{eq:main-bound}
with $\difj=\difm=k$ for every $k\geq1$
(Corollary~\ref{cor:sharpness}).

G.~Cz\'edli \cite[Theorem~2.1]{GC25a} proved the density inequality
in three cases. It holds when $L$ is modular, when every edge of $S$
is an edge of $L$, and when $L$ can be obtained from $S$ through a
sequence of sublattices, adjoining one element at each step.
His question arose from work on congruence counts for lattices of a
given order. G.~Cz\'edli \cite{GC18} found the second-largest count
and the lattices attaining it. C.~Mure\c{s}an and J.~Kulin
\cite{MuresanKulin} determined the next three counts and their lattices.
See G.~Cz\'edli \cite{GC25,GC26} for further results and
G.~Gr\"atzer \cite{GG26g} for a survey. An earlier preprint
\cite{GGcombined} presents the bound and the criterion for density
equality together. The present paper proves the bound and shows that
it is sharp. Part~II \cite{GG26} determines when the two densities
themselves are equal, that is, when $\cd(L)=\cd(S)$.

One might try to prove the count by showing that each congruence
of $S$ has at most $2^r$ extensions to $L$. Consider what happens
when $r=1$. Insert~$c$ between the endpoints of the two-element chain
$S=\{0,1\}$. The resulting chain $L=\{0<c<1\}$ has four
congruences. Three restrict to the equality congruence on $S$. One collapses
neither edge, one collapses $[0,c]$ alone, and one collapses
$[c,1]$ alone.
Only the fourth restricts to the universal congruence on $S$.
Thus the number of congruences doubles, as predicted, although the
equality congruence of $S$ has three extensions.

We count the congruences of $L$. Label each edge by the
least congruence that identifies its endpoints. A congruence
collapses that edge precisely when it contains its label.
Thus edges with the same label are collapsed together. 
Also, a congruence containing a label contains every smaller label.

For each join-irreducible element of $S$, follow the edge from its
lower cover along a covering chain in $L$. When two such edges have
the same label in $S$, we show that their chains have a label in
common in $L$. A congruence then collapses the corresponding edges
on both chains or on neither. We need to record this choice only once. The counting lemma in
Section~\ref{sec:counting} bounds the choices that remain.

\subsection*{Use of AI}

We started out by using AI to check that every finite lattice $L$ of order at most $12$ satisfies the proposed bound for every sublattice $S$. AI checked every  proper sublattice of each of the 307,770 finite lattices of order at most 12, taking one representative from each isomorphism class. The bound held in all 185,830,310 cases. Of these inclusions, 1,118,707 attained the bound. In 949,043 of the equality cases, the exponent was positive. AI conclude that any counterexample must have at least 13 elements.

Once the paper was finished, we asked AI to suggest stylistic changes.

\section{Edges and their congruence labels}\label{sec:background}

All lattices in this paper are finite. A sublattice is a nonempty
subset closed under meet and join. Its least and greatest elements
may differ from those of the containing lattice. We write $0_A$ and
$1_A$ for the least and greatest elements of $A$.

For $a<b$ in $A$, write $a\prec_A b$ if no element of $A$ lies
strictly between $a$ and $b$. Then $b$ \emph{covers} $a$, and the
interval $[a,b]$ is a \emph{prime interval}, or an \emph{edge}.
A cover in $S$ may cease to be a cover in $L$, so we retain the
subscript when both lattices are in use. A \emph{covering chain} from $a$ to $b$ is a sequence
$a=c_0\prec_A c_1\prec_A\cdots\prec_A c_t=b$.
In a \emph{diagram}, each edge is drawn as a segment with its
larger endpoint above its smaller endpoint. Ascending paths give
the order.

\subsection*{Which edges does a congruence collapse?}
A \emph{congruence} $\btheta$ is an equivalence relation compatible with
meet and join. Write $\con_A(a,b)$ for the least congruence
identifying $a$ and $b$. When $a\prec_A b$, we call
$\con_A(a,b)$ the \emph{label} of the edge. Thus $\btheta$
collapses an edge precisely when its label lies below $\btheta$ in
$\Con A$, ordered by inclusion.

Congruence classes are convex. Indeed, if $a\leq x\leq b$ and
$a\equiv b\pmod{\btheta}$, then meeting both sides with $x$ gives
$a\equiv x\pmod{\btheta}$. Thus a congruence identifying the
endpoints of a covering chain collapses each of its edges.
Conversely, collapsing all its edges identifies its endpoints by
transitivity. It follows that for any covering chain from $a$ to $b$,
\begin{equation}\label{eq:chain-labels}
  \con_A(a,b)=\bigvee_{i=1}^{t}\con_A(c_{i-1},c_i).
\end{equation}

Let $\Ji(A)$ denote \emph{the set of join-irreducible elements} 
of $A$. These are the elements $x\ne 0_A$ for which $x=u\vee v$
implies $x=u$ or $x=v$. Equivalently, $x$ has a unique lower
cover, denoted by $x_*$. Every element strictly below $x$ lies below
$x_*$. The other nonzero elements are join-reducible.

The label of every edge is join-irreducible in $\Con A$. We use
the elements of $\Ji(A)$ as \emph{indices}. The label carried by
an index $x$ is the congruence $\con_A(x_*,x)$. By R. Freese
\cite[Lemma~1(1), (3)]{Freese1997}, the map
\begin{align*}
 \Ji(A)&\twoheadrightarrow\Ji(\Con A),\\
 x&\longmapsto\con_A(x_*,x)
\end{align*}
is onto. Thus every join-irreducible congruence occurs as a label.
Different indices can carry the same label.

An \emph{order ideal} of an ordered set $P$ is a subset $I$ with
the property that $p\leq q$ and $q\in I$ imply $p\in I$. Write
$\Id(P)$ for the lattice of order ideals, including the empty
ideal, ordered by inclusion. Since $\Con A$ is a finite
distributive lattice, its order-ideal representation is
\refstepcounter{equation}\label{eq:ideal-representation}
\begin{align*}
 &\Con A\cong\Id(\Ji(\Con A)),\\
 &\btheta\longmapsto\{p\in\Ji(\Con A)\, | \, p\leq\btheta\}.\tag{\theequation}
\end{align*}
The inverse takes an ideal to the join of its members (see G.~Gr\"atzer
\cite[Section~II.1]{GG11}). In particular, to specify a congruence,
we can record a $1$ at the indices whose labels it contains and
a $0$ at all other indices. Equal labels must receive the same
value. If $p\leq q$, a $1$ at $q$ forces a $1$ at $p$.

We shall also use the fact that a join-irreducible element $p$ of a
distributive lattice is \emph{join-prime}. If
$p\leq q_1\vee\cdots\vee q_t$, then distributivity gives
\[
p=(p\wedge q_1)\vee\cdots\vee(p\wedge q_t).
\]
Join-irreducibility now gives $p=p\wedge q_i$ for some $i$, so
$p\leq q_i$.

\subsection*{The upper bound on the number of congruences}
Counting first all subsets of $\Ji(\Con A)$, then all subsets of
$\Ji(A)$, gives
\begin{equation}\label{eq:elementary-count}
  |\Con A|\leq 2^{|\Ji(\Con A)|}
            \leq 2^{|\Ji(A)|}\leq 2^{|A|-1}.
\end{equation}
In a chain, cutting at the unchosen edges gives a chain of intervals,
as in the introduction. The map sending each element to its interval
preserves meet and join. Its kernel therefore collapses exactly the
chosen edges. This gives $2^{|A|-1}$ congruences, including the case
$|A|=1$. If $A$ contains incomparable
elements $u$ and $v$, their join is join-reducible. Then
$|\Ji(A)|\leq |A|-2$, and $A$ has fewer congruences than the
chain of the same order.

\subsection*{An index for a given edge}
For the proof of the \MainTheorem{} we need to choose an index for an
edge $[a,b]$ and know where that index lies in $A$. The index $f$
must satisfy $f\leq b$ and $f\not\leq a$. These inequalities will
distinguish indices chosen for different edges. The following
transposition occurs in the proof of Lemma~3.4 in
G.~Cz\'edli \cite{GC25a}.

\begin{lemma}\label{lem:transposition}
Let $a\prec_A b$. Choose a minimal element $f$ of the set
$\{z\in A\, | \,z\leq b,\ z\not\leq a\}$. Then
$f\in\Ji(A)$ and
\begin{align*}
 f_*&=f\wedge a,\\
 f\vee a&=b,\\
 \con_A(f_*,f)&=\con_A(a,b).
\end{align*}
\end{lemma}

\begin{proof}
The choice is possible because $b$ itself qualifies. Every $z<f$
lies below $b$, so minimality gives $z\leq a$. Consequently
$z\leq f\wedge a$. Since $f\not\leq a$, the element $f\wedge a$
lies strictly below $f$ and is its unique lower cover. Also,
$a<f\vee a\leq b$. The cover $a\prec_A b$ gives $f\vee a=b$.

To compare the labels, join the endpoints of $[f_*,f]$ with $a$.
This gives the endpoints $a,b$. Thus any congruence collapsing
$[f_*,f]$ collapses $[a,b]$. In the other direction, meeting $a,b$
with $f$ gives $f_*,f$. The two edges have the same label.
\end{proof}

\begin{figure}[htbp]
\centering
\begin{tikzpicture}[x=1cm,y=.85cm]
  \node[latold,label=below:$f_*$] (s) at (0,0) {};
  \node[latold,label=left:$a$] (a) at (-.95,1) {};
  \node[latold,label=right:$f$] (f) at (.95,1) {};
  \node[latold,label=above:$b$] (b) at (0,2) {};
  \draw[latedge] (s)--(f) (a)--(b);
  \draw[densely dashed] (s)--(a) (f)--(b);
\end{tikzpicture}
\caption{The transposition in Lemma~\ref{lem:transposition} when
$f<b$. The solid segments are the two edges with the same label.
The dashed segments represent strict inequalities.}
\label{fig:transposition}
\end{figure}
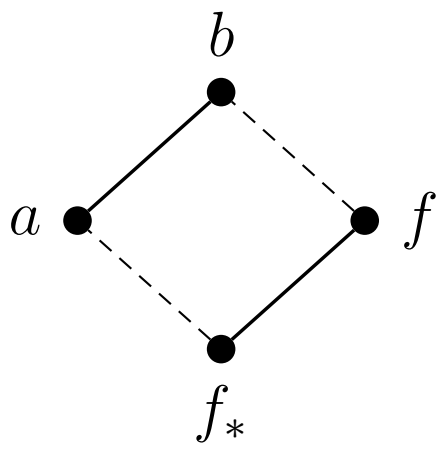

Figure~\ref{fig:transposition} shows the case $f<b$. The other
possibility is $f=b$, in which case $f_*=a$ and the two edges
are equal.

\section{Counting binary assignments}\label{sec:counting}

Consider three indices $1,2,3$, each of which may receive the value $0$
or $1$. Suppose that assigning $1$ to index $3$ forces both $1$ and $2$
to receive $1$. There are five possible assignments. In the order
$1,2,3$, they are
\[
\bigl\{(0,0,0), (1,0,0), (0,1,0), (1,1,0), (1,1,1)\bigr\}.
\]
Regard $\{1,2\}$ as one group and $\{3\}$ as another. Three of the
assignments are constant on each group, namely $(0,0,0)$, $(1,1,0)$,
and $(1,1,1)$. Order the groups by $\{1,2\}<\{3\}$. The groups
given value $1$ by these three assignments form, respectively, the
empty ideal, the one-element ideal, and the whole chain.

We shall use the same comparison for an arbitrary finite ordered
set $P$. For each $p\in P$, take a nonempty finite set $B_p$ of
indices. Assume that these sets are pairwise disjoint, and write
$B=\bigcup_{p\in P} B_p$. An assignment is a function
$v\colon B\to\{0,1\}$. A relation $R$ specifies the implications
it must satisfy. We call $v$ \emph{admissible} if
\[
(j,i)\in R \text{ implies that } v(j)\leq v(i).
\]

\begin{lemma}\label{lem:monotone-groups}
Let $P$ be a nonempty finite ordered set, with index sets $B_p$ as
above. Suppose that
\begin{equation}\label{eq:implication-relation}
 R\subseteq\bigcup_{p<q}(B_q\times B_p).
\end{equation}
Suppose also that, for each pair $p<q$, every index in the lower
group receives an implication from the upper group. That is,
\begin{equation}\label{eq:implication-coverage}
 \text{for every } i\in B_p \text{ there exists } j\in B_q
     \text{ with }(j,i)\in R .
\end{equation}
If $M=|B|$, then the number of admissible assignments is at most
\[
2^{M-|P|}\,|\Id(P)|.
\]
\end{lemma}

\begin{proof}
We make the groups constant one at a time, starting at the top.
When we reach a group, every group above it will already have a
single value. List the elements of $P$ as $p_1,\dots,p_k$ by successively
removing a maximal element. Thus every $q>p_s$ occurs before $p_s$.
Let $\mathcal A_s$ be the family of admissible assignments that are
constant on each of $B_{p_1},\ldots,B_{p_s}$. In particular,
$\mathcal A_0$ contains all admissible assignments. For $1\leq s\leq k$, we claim that
\begin{equation}\label{eq:one-constancy-step}
 |\mathcal A_{s-1}|\leq 2^{|B_{p_s}|-1}|\mathcal A_s|.
\end{equation}

To prove the claim, write
\begin{align*}
 p&=p_s,\\
 b&=|B_p|.
\end{align*} Fix the values
outside $B_p$ in any way that occurs in $\mathcal A_{s-1}$.
We compare the number of extensions to $B_p$ with the number of
constant extensions. Every upper group $B_q$ with $q>p$ already
has a constant value.

If one such group $B_q$ has value $1$, condition
\eqref{eq:implication-coverage} forces $v(i)=1$ for every $i\in B_p$.
The fixed values consequently have just one extension, and it is
constant.

Suppose now that every upper group has value $0$. An index $j\in B_p$
must receive $0$ if an implication from $j$ ends at an index already
assigned $0$ in a lower group. Let $F$ be the set of all such $j$. Every other index
of $B_p$ is free. Indeed, the implications entering $B_p$ start at
$0$, the implications leaving a free index end at $1$, and
\eqref{eq:implication-relation} excludes implications within $B_p$.
Thus there are exactly $2^{b-|F|}$ extensions. If $F$ is nonempty,
there are at most $2^{b-1}$ extensions and exactly one constant
extension, the all-zero assignment. If $F$ is empty, there are $2^b$
extensions, of which two are constant.

In each case the number of extensions is at most $2^{b-1}$ times
the number of constant extensions. Summing over the fixed outside
values proves \eqref{eq:one-constancy-step}.

It remains to count the assignments in $\mathcal A_k$. For such an
assignment let $I$ consist of the $p$ for which $B_p$ has value $1$.
If $q\in I$ and $p<q$, then \eqref{eq:implication-coverage} forces
every index in $B_p$ to receive $1$. Hence $I$ is an order ideal.
Conversely, given an order ideal $I$, assign $1$ throughout $B_p$
for $p\in I$ and $0$ throughout every other group. All the
implications hold because they go from an upper group to a lower
one. This gives a bijection between $\mathcal A_k$ and $\Id(P)$.
Multiplying \eqref{eq:one-constancy-step} over $s$ now gives the
bound, since
\begin{align*}
\sum_{p\in P}(|B_p|-1)&=M-|P|.&&\qedhere
\end{align*}
\end{proof}

In the opening example the lemma gives the upper bound
$2^{3-2}\cdot3=6$ for the five assignments. To see why
\eqref{eq:implication-coverage} is needed, take two singleton groups
indexed by a chain $p<q$, and give them no implication. All four
assignments are then allowed, whereas the claimed upper bound would
be three.

\subsection*{Examples of edge labels}
In the chain $L=\{0<c<1\}$ from the introduction, put
\begin{align*}
 &\bgamma_1=\con_L(0,c),\\
 &\bgamma_2=\con_L(c,1).
\end{align*}
By convexity, the endpoints $0,1$ are identified precisely when
both edges are collapsed. In terms of the labels, this says
\[
\con_L(0,1)=\bgamma_1\vee\bgamma_2.
\]
The two labels are incomparable. For the single label of the
sublattice $\{0,1\}$ we therefore need a group of two indices
in $L$. Their four possible pairs of values all occur.
Lemma~\ref{lem:monotone-groups} gives the exact count
$2^{2-1}|\Id(\{p\})|=4$ for a one-element ordered set $\{p\}$.

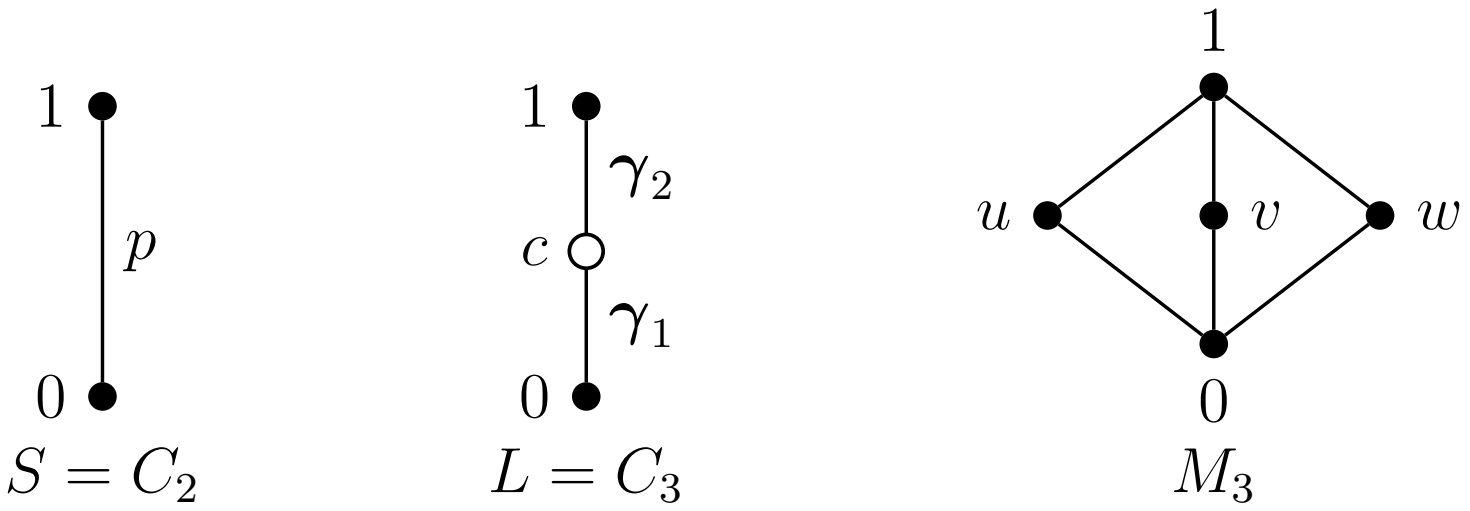
\begin{figure}[htbp]
\centering
\begin{tikzpicture}[x=1cm,y=.8cm]
  \node[latold,label=left:$0$] (s0) at (0,0) {};
  \node[latold,label=left:$1$] (s1) at (0,2.4) {};
  \draw[latedge] (s0)--node[right]{$p$}(s1);
  \node at (0,-.65) {$S=C_2$};
  \node[latold,label=left:$0$] (l0) at (3.2,0) {};
  \node[latnew,label=left:$c$] (lc) at (3.2,1.2) {};
  \node[latold,label=left:$1$] (l1) at (3.2,2.4) {};
  \draw[latedge] (l0)--node[right]{$\bgamma_1$}(lc)
                      --node[right]{$\bgamma_2$}(l1);
  \node at (3.2,-.65) {$L=C_3$};
\end{tikzpicture}\qquad\qquad\begin{tikzpicture}[x=1.1cm,y=.85cm]
 \node[latold,label=below:$0$] (z) at (0,0) {};
 \node[latold,label=left:$u$] (u) at (-1,1) {};
 \node[latold,label=right:$v$] (v) at (0,1) {};
 \node[latold,label=right:$w$] (w) at (1,1) {};
 \node[latold,label=above:$1$] (t) at (0,2) {};
 \draw[latedge] (z)--(u)--(t) (z)--(v)--(t) (z)--(w)--(t);
 \node at (0,-1.02) {$M_3$};
\end{tikzpicture}
\caption{On the left, one edge of $C_2$ gives two incomparable
labels in $C_3$. On the right, all six edges of $M_3$ have the
same label.}
\label{fig:split-edge}\label{fig:m3}
\end{figure}

Distinct indices can also carry the same label.
In the diamond $M_3$ of Figure~\ref{fig:m3}, the three atoms
$u,v,w$ are distinct join-irreducible elements. Each of the edges $[0,u]$, $[0,v]$, $[0,w]$
generates the universal congruence. For example, if $0\equiv u$,
joining with $v$ gives $v\equiv1$. Meeting with $w$ then gives
$0\equiv w$, and joining with $u$ gives $u\equiv1$.
Thus a congruence that collapses $[0,u]$ identifies $0$ with $1$.
Symmetry gives the same conclusion for the other two atoms, and the
dual argument applies to the upper edges. In particular, the
three-element sublattice $\{0,u,1\}$ has two congruences that
collapse just one of its edges. Neither extends to $M_3$.

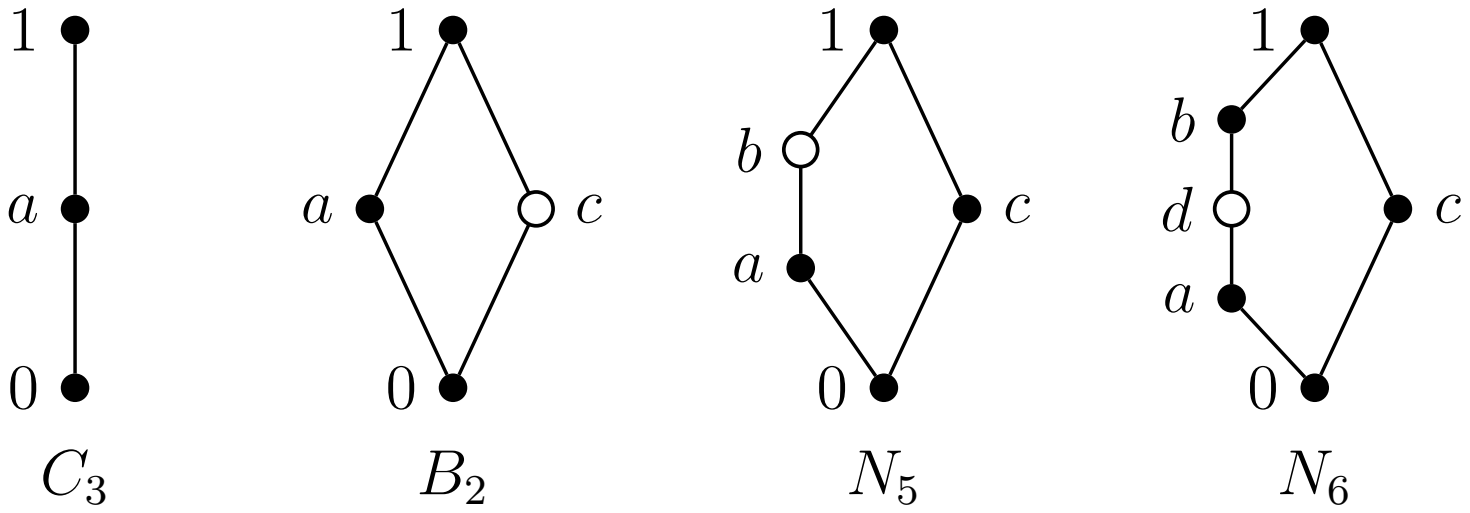
\begin{figure}[htbp]
\centering
\begin{tikzpicture}[x=1cm,y=.87cm]
 \begin{scope}
  \node[latold,label=left:$0$] (z) at (0,0) {};
  \node[latold,label=left:$a$] (a) at (0,1.36) {};
  \node[latold,label=left:$1$] (t) at (0,2.72) {};
  \draw[latedge] (z)--(a)--(t);
  \node at (0,-.68) {$C_3$};
 \end{scope}
 \begin{scope}[xshift=2.5cm]
  \node[latold,label=left:$0$] (z) at (0,0) {};
  \node[latold,label=left:$a$] (a) at (-.55,1.36) {};
  \node[latnew,label=right:$c$] (c) at (.55,1.36) {};
  \node[latold,label=left:$1$] (t) at (0,2.72) {};
  \draw[latedge] (z)--(a)--(t) (z)--(c)--(t);
  \node at (0,-.68) {$B_2$};
 \end{scope}
 \begin{scope}[xshift=5.35cm]
  \node[latold,label=left:$0$] (z) at (0,0) {};
  \node[latold,label=left:$a$] (a) at (-.55,.91) {};
  \node[latnew,label=left:$b$] (b) at (-.55,1.81) {};
  \node[latold,label=right:$c$] (c) at (.55,1.36) {};
  \node[latold,label=left:$1$] (t) at (0,2.72) {};
  \draw[latedge] (z)--(a)--(b)--(t) (z)--(c)--(t);
  \node at (0,-.68) {$N_5$};
 \end{scope}
 \begin{scope}[xshift=8.2cm]
  \node[latold,label=left:$0$] (z) at (0,0) {};
  \node[latold,label=left:$a$] (a) at (-.55,.68) {};
  \node[latnew,label=left:$d$] (d) at (-.55,1.36) {};
  \node[latold,label=left:$b$] (b) at (-.55,2.04) {};
  \node[latold,label=right:$c$] (c) at (.55,1.36) {};
  \node[latold,label=left:$1$] (t) at (0,2.72) {};
  \draw[latedge] (z)--(a)--(d)--(b)--(t) (z)--(c)--(t);
  \node at (0,-.68) {$N_6$};
 \end{scope}
\end{tikzpicture}
\caption{Four successive sublattices. A hollow vertex is the element
adjoined at that step. Their densities, from left to right, are
$1$, $1/2$, $5/16$, and $7/32$.}
\label{fig:sequence}
\end{figure}

The last two lattices of Figure~\ref{fig:sequence} give an example
that we shall follow through the proof. In the pentagon $N_5$,
the long arm is $0<a<b<1$ and the other arm is $0<c<1$.
In $N_6$ the edge $[a,b]$ splits at $d$. Both new edges can be
collapsed independently when $0$, $c$, and $1$ stay in distinct
classes. We shall see which other edges force both of them to collapse.

\FloatBarrier
\section{Proof of the Main Theorem}\label{sec:quantitative}

Put $r=|L|-|S|$. The $|A|-1$ nonzero elements of a finite lattice
$A$ comprise its join-reducible and join-irreducible elements. Hence $\lvert\Ji(A)\rvert=|A|-1-j(A)$.
Subtracting the identity for $S$ from that for $L$ gives
\begin{equation}\label{eq:irreducible-difference}
 |\Ji(L)|-|\Ji(S)|=r-\difj .
\end{equation}
By the definition of density, the join-reducible part of
the \MainTheorem{} is the inequality
\begin{equation}\label{eq:count-target}
 |\Con L|\leq 2^{r-\difj}|\Con S|.
\end{equation}

\begin{proof}[Proof of the \MainTheorem]
We first prove the estimate for join-reducibility. By
\eqref{eq:irreducible-difference}, we can write the desired count
\eqref{eq:count-target} in the form
\begin{equation}\label{eq:join-count-goal}
 \frac{|\Con L|}{2^{|\Ji(L)|}}
      \leq \frac{|\Con S|}{2^{|\Ji(S)|}}.
\end{equation}
Each side is the proportion of binary assignments to the
join-irreducible elements that come from congruences. If $S$ has
one element, the right-hand side is $1$, and the assertion follows
from \eqref{eq:elementary-count}. We assume that $|S|\geq2$.

\smallskip
\noindent\emph{The label of an edge of $S$ in $L$.}
Write
\begin{align*}
 P&=\Ji(\Con S),\\
 Q&=\Ji(\Con L).
\end{align*} 
For each
$x\in\Ji(S)$, let $a_x$ be its unique lower cover in $S$ and put
$p_x=\con_S(a_x,x)$. Every $p\in P$ occurs as a $p_x$. In $L$,
the same two endpoints generate the congruence $\con_L(a_x,x)$.

Suppose $p_x\leq p_y$. The restriction of $\con_L(a_y,y)$ to
$S$ identifies $a_y$ with $y$, so it contains $p_y$. It therefore
contains $p_x$ and identifies $a_x$ with $x$. Hence
\begin{equation}\label{eq:lifted-label-order}
 p_x\leq p_y\text{ implies that }
 \con_L(a_x,x)\leq\con_L(a_y,y).
\end{equation}
In particular, equal labels in $S$ give equal congruences in $L$.
We can thus associate to each $p\in P$ the nonzero congruence obtained from any $x$ with $p_x=p$,
\[
\blambda_p=\con_L(a_x,x).
\]
The association is isotone by \eqref{eq:lifted-label-order}. Thus
\[
p\leq q\text{ implies that }
  \blambda_p\leq\blambda_q.
\]

\smallskip
\noindent\emph{Indices along a covering chain.}
An index is an element $f\in\Ji(L)$. Its label is
$\bdelta(f)=\con_L(f_*,f)\in Q$. A congruence $\btheta$ of $L$
assigns a value to each index by the rule
\begin{align*}
e_{\btheta}(f)=
 \begin{cases}
 1,&\bdelta(f)\leq\btheta;\\
 0,&\text{otherwise}.
 \end{cases}
\end{align*}
These values determine $\btheta$. Indeed, every member of $Q$
occurs as a label, so the values specify the order ideal
corresponding to $\btheta$ in \eqref{eq:ideal-representation}.

For each $x\in\Ji(S)$, choose a covering chain in $L$,
\[
a_x=c_{x,0}\prec_L c_{x,1}\prec_L\cdots
           \prec_L c_{x,m_x}=x.
\]
For its $i$th edge, Lemma~\ref{lem:transposition} gives an index
$f_{x,i}$ with
\refstepcounter{equation}\label{eq:edge-index-label}
\begin{align*}
 &\bdelta(f_{x,i})=\con_L(c_{x,i-1},c_{x,i}),\\
 &f_{x,i}\leq c_{x,i},\\
 &f_{x,i}\not\leq c_{x,i-1}.\tag{\theequation}
\end{align*}
On a given chain these indices are distinct. If $i<j$, then
$f_{x,i}\leq c_{x,j-1}$, whereas $f_{x,j}\not\leq c_{x,j-1}$.

The indices from different chains are also distinct. To see
this, suppose that $f$ occurs on the chains for $x$ and $y$,
where $x\ne y$. Then $f\leq x\wedge y$. This meet belongs to
$S$ and lies strictly below at least one of $x,y$, say $x$.
Since $a_x$ is the greatest element of $S$ strictly below $x$,
we have $f\leq x\wedge y\leq a_x$. If $f=f_{x,i}$, then
$f\leq a_x\leq c_{x,i-1}$, contrary to \eqref{eq:edge-index-label}.

\smallskip
\noindent\emph{The labels common to the chains for $p$.}
For $p\in P$, let $X_p$ consist of the join-irreducible
elements of $S$ with label $p$. Thus
\[
X_p=\{x\in\Ji(S)\, | \, p_x=p\}.
\]
The nonempty sets $X_p$ partition $\Ji(S)$, so
\begin{equation}\label{eq:t-sum}
  \sum_{p\in P}|X_p|=|\Ji(S)|.
\end{equation}
Which labels of $L$ are certain to occur on the chain for every
$x\in X_p$?
Consider the maximal members of $Q$ below $\blambda_p$,
\[
T_p=\Max\{u\in Q\, | \,u\leq\blambda_p\}.
\]
The congruence $\blambda_p$ is nonzero, so $T_p$ is nonempty.
Every join-irreducible below $\blambda_p$ lies below a member
of $T_p$, and hence
\[
\blambda_p=\bigvee T_p.
\]

Fix $x\in X_p$. By the chain formula \eqref{eq:chain-labels},
\[
\blambda_p=\bigvee_{i=1}^{m_x}\bdelta(f_{x,i}).
\]
If $u\in T_p$, then $u$ is join-prime in $\Con L$. Thus
$u\leq\bdelta(f_{x,i})$ for some $i$. This edge label belongs to
$Q$ and lies below $\blambda_p$. The maximality of $u$ gives
$u=\bdelta(f_{x,i})$. We have proved that every $u\in T_p$
occurs on every chain for $p$.

For instance, take $S=N_5$ and $L=N_6$ in Figure~\ref{fig:sequence}.
For $p=\con_S(a,b)$ the chain in $L$ is $a\prec_L d\prec_L b$.
Its two edge labels are incomparable. Collapsing either edge alone
gives a congruence because the interior elements of the long arm have
the same meet and join with $c$. Thus $T_p$ consists of both labels,
and $\blambda_p$ is their join.

\smallskip
\noindent\emph{Deleting one coordinate on each further chain.}
For each $p$, choose one $x_p\in X_p$. On the chain for
$x_p$, select one index for each label in $T_p$. Denote the
set of selected indices by $B_p$. The label map gives a
bijection
\[
\bdelta|_{B_p}\colon B_p\text{ implies that } T_p.
\]
In particular, $B_p$ is nonempty. The sets $B_p$ are pairwise
disjoint by the distinctness of indices on different chains.

Now fix one $i_p\in B_p$. On the chain for each
$x\in X_p-\{x_p\}$, the label $\bdelta(i_p)$ occurs. Choose one
index $h_x$ with that label and delete its coordinate. For every congruence $\btheta$ of $L$, equality of labels gives
\begin{equation}\label{eq:recover-coordinate}
  e_{\btheta}(h_x)=e_{\btheta}(i_p).
\end{equation}
Let $D_p$ consist of the deleted indices for $p$. Let $C$ be the
set of all indices we retain, and let $B$ consist of the indices
we selected on the representative chains. Thus
\begin{align*}
 D_p&=\{h_x\, | \,x\in X_p-\{x_p\}\},\\
 C&=\Ji(L)-\bigcup_{p\in P}D_p,\\
 B&=\bigcup_{p\in P}B_p.
\end{align*}
The $|X_p|-1$ further chains for $p$ each contribute one deleted
index. These indices are all distinct. Every representative index
is retained, so $B\subseteq C$. The set $C$ also retains every
index outside $B$ that was not selected for deletion.

To recover a congruence from its values on $C$, restore the value
at each $h_x\in D_p$ by reading the value at $i_p\in B_p$,
as in \eqref{eq:recover-coordinate}. We now have the value at every
index in $\Ji(L)$, and these values determine the congruence.
We obtain the injection
\refstepcounter{equation}\label{eq:retained-injection}
\begin{align*}
 &\Con L\hookrightarrow\{0,1\}^{C},\\
 &\btheta\longmapsto e_{\btheta}|_C .\tag{\theequation}
\end{align*}
Writing $N=|C|$ and using \eqref{eq:t-sum}, we obtain
\refstepcounter{equation}\label{eq:number-coordinates}
\begin{align*}
 N&=|\Ji(L)|-\sum_{p\in P}(|X_p|-1)\\
  &=|\Ji(L)|-|\Ji(S)|+|P|.\tag{\theequation}
\end{align*}

For example, take $S=L=M_3$. The three atoms have the same label
$p$, so $X_p$ consists of all three. We retain the coordinate
at one atom and recover the other two from it. The one remaining
bit distinguishes the two congruences of $M_3$.

\smallskip
\noindent\emph{The implications between the retained groups.}
Take $p<q$ in $P$ and $i\in B_p$. By isotonicity,
\[
\bdelta(i)\leq\blambda_p\leq\blambda_q.
\]
Consequently $\bdelta(i)$ lies below some maximal member of $Q$
below $\blambda_q$. This member belongs to $T_q$, so it has
the form $\bdelta(j)$ for some $j\in B_q$. Every congruence
containing $\bdelta(j)$ contains $\bdelta(i)$. In coordinates, this
says
\begin{equation}\label{eq:value-implication}
 e_{\btheta}(j)\leq e_{\btheta}(i).
\end{equation}
Choose one such $j$ for each pair $p<q$ and each $i\in B_p$.
The pairs $(j,i)$ form a relation $R$ from upper groups to lower
groups. Every index in $B_p$ receives an implication from $B_q$
whenever $p<q$. This is the coverage condition in
Lemma~\ref{lem:monotone-groups}.

Put $M=|B|$. Each congruence of $L$ satisfies the selected
implications by \eqref{eq:value-implication}. Lemma~\ref{lem:monotone-groups}
therefore gives at most $2^{M-|P|}|\Id(P)|$ choices for its values
on $B$. An admissible assignment on $B$ need not come from a
congruence. For an upper bound we may count it anyway.
For each such assignment, the $N-M$ indices of $C$ outside $B$
contribute at most $2^{N-M}$ choices, even if there are further
relations among their values. By \eqref{eq:retained-injection},
\begin{align*}
 |\Con L|&\leq 2^{N-M}\,2^{M-|P|}|\Id(P)|\\
          &=2^{N-|P|}|\Id(P)|\\
          &=2^{|\Ji(L)|-|\Ji(S)|}|\Con S|.
\end{align*}
The last step uses \eqref{eq:number-coordinates} for the exponent
and the order-ideal representation of $\Con S$ for the other factor.
This proves \eqref{eq:join-count-goal}.

\begin{samepage}
By \eqref{eq:irreducible-difference} the final exponent is $r-\difj$.
Dividing by $2^{|L|-1}$ and using $r=|L|-|S|$ gives
\[
 \cd(L)\leq 2^{-\difj}\cd(S).
\]
Apply this estimate to the dual inclusion. Duality preserves
congruences and interchanges join-reducible and meet-reducible
elements. Thus
\[
 \cd(L)\leq 2^{-\difm}\cd(S).
\]
The smaller of the two upper bounds is the one in \eqref{eq:main-bound}.
\end{samepage}
\end{proof}

\subsection*{Following an edge of the pentagon}
Return to $S=N_5\subsetneq N_6=L$ in Figure~\ref{fig:sequence}.
Let us identify all the groups and carry out the count.
The join-irreducible elements of $S$ are $b,a,c$. Denote their
labels by $p,q,t$, respectively. The table follows their edges into $L$.
Its last two columns distinguish a label from the index carrying it.

\begin{center}
\begin{tabular}{@{}ccll@{}}
Label $s$ & Edge in $S$ & Labels in $T_s$ & Indices in $B_s$\\
\hline
$p$ & $[a,b]$ & $\con_L(a,d),\ \con_L(d,b)$ & $d,b$\\
$q$ & $[0,a]$ & $\con_L(0,a)$ & $a$\\
$t$ & $[0,c]$ & $\con_L(0,c)$ & $c$
\end{tabular}
\end{center}

Why does $1$ at either $a$ or $c$ force $1$ at both $d$ and $b$?
If $0\equiv a$, joining with~$c$ gives $c\equiv1$.
Meeting with $b$ then gives $0\equiv b$.
Convexity collapses both $[a,d]$ and $[d,b]$.
If $0\equiv c$, joining with $a$ gives $a\equiv1$, with the same
consequence. If both indices $a,c$ receive
$0$, the two middle edges can be collapsed independently.
Each of the four choices partitions the chain $a<d<b$ into
intervals and leaves $0,c,1$ as singletons. This is a congruence
because $a,d,b$ all have meet $0$ and join $1$ with $c$.
In particular, the two labels in $T_p$ are incomparable.

If the values at $a,c$ are $(1,0)$, the two blocks are
$\{0,a,d,b\}$ and $\{c,1\}$. For $(0,1)$ they are
$\{0,c\}$ and $\{a,d,b,1\}$. In each case the map taking the
two blocks to the two elements of a chain preserves meet and join.
A $1$ at both indices gives the universal congruence.
We have accounted for $4+1+1+1=7$ congruences of $L$.

In $S$ the same argument has just one middle edge, $[a,b]$.
Its label $p$ lies below each of the incomparable labels $q,t$.
Any order ideal either is empty or contains $p$ and an arbitrary
subset of $\{q,t\}$. Thus $P$ has five order ideals. Each old label has just one
index, so there is no coordinate to delete. Here $C=B=\{a,b,c,d\}$.
With $M=4$ and $|P|=3$, Lemma~\ref{lem:monotone-groups} gives the
upper bound $2^{4-3}\cdot5=10$.
All seven assignments satisfying the selected implications occur.
The difference between seven and ten comes from the estimate in the lemma.

\section{Examples and sharpness}\label{sec:examples}

\subsection*{A strict inequality with both differences zero}
Figure~\ref{fig:sequence} starts with the inclusion,
$C_3\subsetneq B_2$ from the Introduction. In the next two
inclusions, we lengthen one arm of the square. In these
three lattices, the top is the only join-reducible element
and the bottom the only meet-reducible element. Each step adjoins
one element, so Cz\'edli's earlier theorem already gives the weak
inequality. The first inclusion attains the quantitative bound.
At each of the last two steps both differences are zero, yet the
density decreases.

Here is one count for all three lattices $B_2,N_5,N_6$.
Write their arms as $0<x_1<\cdots<x_s<1$ and $0<c<1$,
where $s=1,2,3$, respectively. Suppose first that $0,c,1$
are in distinct congruence classes. Each $x_i$ is then in a
different class from each of $0,c,1$. For instance, identifying
$x_i$ with $0$ and joining with $c$ would identify $1$ with $c$.
The dual argument separates $x_i$ from $1$, and identifying
$x_i$ with $c$ would also identify $x_i$ with their meet $0$.
Among the $x_i$, any choice of consecutive edges may be
collapsed. Indeed, each $x_i$ has the same meet $0$ and the
same join $1$ with $c$, so each of the $2^{s-1}$ interval
partitions of this chain gives a congruence.

If $0$ is identified with $c$, joining with $x_i$ identifies
every $x_i$ with $1$. This gives the two-block congruence with
blocks $\{0,c\}$ and $\{x_1,\ldots,x_s,1\}$, or the universal
congruence. Dually, identifying $c$ with $1$ gives the other
two-block congruence or the universal one. Both two-block partitions
do give congruences. In each, the lower block is an ideal and the
upper block is a filter. Sending them to the two elements of a chain
preserves meet and join. This gives $2^{s-1}+3$ congruences. In particular, passing from $B_2$ to
$N_5$ increases the count from four to five, while the comparison chain doubles its count on gaining one element. This accounts for the
strict decrease from $1/2$ to $5/16$.

\subsection*{When the two differences are unequal}
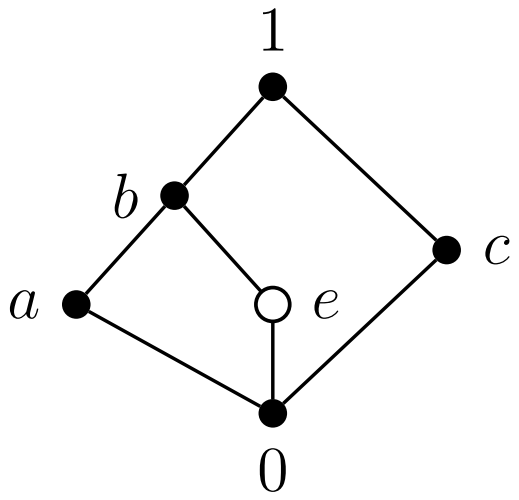
\begin{figure}[htbp]
\centering
\begin{tikzpicture}[x=1cm,y=.72cm]
 \node[latold,label=below:$0$] (z) at (0,0) {};
 \node[latold,label=left:$a$] (a) at (-1.30,1) {};
 \node[latnew,label=right:$e$] (e) at (0,1) {};
 \node[latold,label=left:$b$] (b) at (-.65,2) {};
 \node[latold,label=right:$c$] (c) at (1.15,1.5) {};
 \node[latold,label=above:$1$] (t) at (0,3) {};
 \draw[latedge] (z)--(a)--(b)--(t) (z)--(e)--(b) (z)--(c)--(t);
\end{tikzpicture}
\caption{The filled vertices form $N_5$. Adjoining $e$ makes
$b$ join-reducible.}
\label{fig:unequal-differences}
\end{figure}

Start again with the pentagon $S=N_5$ in Figure~\ref{fig:sequence}.
This time adjoin an element $e$ between $0$ and $b$, incomparable
with $a$ and $c$. The resulting lattice $L$ is shown in
Figure~\ref{fig:unequal-differences}. The element $b$ is now
join-reducible, since $b=a\vee e$. Thus $L$ has two
join-reducible elements, $b$ and $1$, while $S$ has only $1$.
In both lattices $0$ is the only meet-reducible element. Hence
\begin{align*}
 \difj&=1,\\
 \difm&=0.
\end{align*}
Since $\cd(S)=5/16$, the join estimate gives $\cd(L)\leq 5/32$.
The meet estimate gives only $\cd(L)\leq 5/16$.

We can count the congruences of $L$ directly. The sets
$\{0,a,e,b\}$ and $\{c,1\}$ are the blocks of a congruence
$\btheta$. Indeed, the first is the ideal below $b$ and the second
is the filter above $c$, so mapping them to $0$ and $1$,
respectively, preserves meets and joins.

Every nonidentity congruence collapses an edge. Collapsing an
edge of the lower square collapses $[0,a]$ or $[0,e]$, since
opposite edges of a square have the same label. Joining with $c$
then identifies $c$ with $1$. Whenever $c$ and $1$ are
identified, meeting with $b$ identifies $0$ with $b$, so the
congruence contains $\btheta$. It remains to check $[b,1]$ and $[0,c]$.
Collapsing $[b,1]$ identifies $0$ with $c$ by meeting with $c$.
If $0$ and $c$ are identified, joining first with $a$ and then,
separately, with $e$ identifies both $a$ and $e$ with $1$.
Their meet $0$ is then identified with $1$.

Thus every nonidentity congruence contains $\btheta$. As
$\btheta$ has two blocks, the only larger congruence is universal.
The three congruences are equality, $\btheta$, and the universal
congruence, giving $\cd(L)=3/32$.

\subsection*{Sharpness for every exponent}
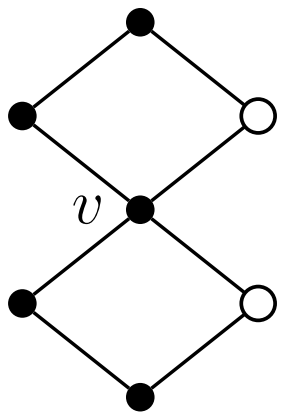
\begin{figure}[htbp]
\centering
\begin{tikzpicture}[x=1cm,y=.62cm]
 \node[latold] (z) at (0,0) {};
 \node[latold] (a) at (-.78,1) {};
 \node[latnew] (b) at (.78,1) {};
 \node[latold,label=left:$v$] (v) at (0,2) {};
 \node[latold] (c) at (-.78,3) {};
 \node[latnew] (d) at (.78,3) {};
 \node[latold] (t) at (0,4) {};
 \draw[latedge] (z)--(a)--(v)--(c)--(t) (z)--(b)--(v)--(d)--(t);
\end{tikzpicture}
\caption{The sharpness example for $k=2$. The filled vertices form
a chain of order five. The squares share the vertex $v$.
Both lattices have $16$ congruences.
The glued sum has order seven and density $16/64=1/4$.}
\label{fig:glued-sum}
\end{figure}

For the sharpness examples, we shall use the \emph{glued sum}
$A\mathbin{\dot{+}}B$. Identify $1_A$ with $0_B$ and place every element
of $A$ below every element of $B$. In Figure~\ref{fig:glued-sum}, both factors are squares.

A congruence of $A\mathbin{\dot{+}}B$ is determined by its restrictions to
$A$ and $B$. To see this, let $v$ be their common element.
For $a\in A$ and $b\in B$, we have $a\leq v\leq b$.
Thus $a$ and $b$ are congruent exactly when each is congruent to
$v$. Both tests are made inside the factors.

Conversely, let $\balpha\in\Con A$ and $\bbeta\in\Con B$.
Realize $A\mathbin{\dot{+}}B$ as the sublattice
$(A\times\{0_B\})\cup(\{1_A\}\times B)$ of $A\times B$.
Restricting the product congruence $\balpha\times\bbeta$ to this
sublattice gives the required extension. Since
$|A\mathbin{\dot{+}}B|=|A|+|B|-1$, we obtain
\refstepcounter{equation}\label{eq:glued-sum}
\begin{align*}
 &|\Con(A\mathbin{\dot{+}}B)|=|\Con A|\,|\Con B|,\\
 &\cd(A\mathbin{\dot{+}}B)=\cd(A)\cd(B).\tag{\theequation}
\end{align*}

\begin{corollary}\label{cor:sharpness}
For every integer $k\geq1$ there are a finite lattice $L$ and a
sublattice $S$ such that
\begin{align*}
 &\difj=\difm=k,\\
 &\cd(S)=1,\\
 &\cd(L)=2^{-k}.
\end{align*}
\end{corollary}

\begin{proof}
Glue $k$ copies of $B_2$ from bottom to top. In each square
choose one of its two three-element maximal chains. These chains
form a sublattice $S$ of the glued sum $L$. Each square after the
first adds two elements to $S$ and three elements to $L$. Thus
$S$ is a chain of order $2k+1$, and $L$ has order $3k+1$.
The chain $S$ has $2^{2k}=4^k$ congruences, and $L$ has $4^k$
congruences by \eqref{eq:glued-sum}. The counts agree. The extra
$k$ elements of $L$ account for the factor $2^{-k}$ in density. Indeed,
\begin{align*}
 &\cd(S)=1,\\
 &\cd(L)=\frac{4^k}{2^{3k}}=2^{-k}.
\end{align*}
The join-reducible elements of $L$ are precisely the tops of its
$k$ squares. Dually, the meet-reducible elements are precisely
their bottoms. A shared vertex is counted once as a top and once
as a bottom. Since $S$ is a chain, $j(S)=m(S)=0$, proving
$\difj=\difm=k$.
\end{proof}

\end{document}